\documentclass[12pt]{article}
\usepackage[utf8]{inputenc}
\usepackage[T1]{fontenc}
\usepackage{amsmath, amssymb, amsthm, mathtools, mathrsfs}
\usepackage{geometry}
\usepackage{tikz}
\usepackage[pdfencoding=auto, psdextra]{hyperref}

\DeclareMathOperator{\Irr}{Irr}
\DeclareMathOperator{\Mc}{Mc}
\DeclareMathOperator{\Van}{Van}
\DeclareMathOperator{\diag}{diag}
\DeclareMathOperator{\GL}{GL}
\DeclareMathOperator{\SL}{SL}

\DeclareMathOperator{\Cl}{Cl}
\DeclareMathOperator{\conj}{conj}
\DeclareMathOperator{\CF}{CF}
\newcommand{\CC}{\mathbb{C}}
\newcommand{\FF}{\mathbb{F}}

\newcommand{\ZZ}{\mathbb{Z}}

\newtheorem{theorem}{Theorem}[section]
\newtheorem{proposition}[theorem]{Proposition}
\newtheorem{lemma}[theorem]{Lemma}
\newtheorem{corollary}[theorem]{Corollary}
\newtheorem{definition}[theorem]{Definition}

\title{The Structure of Character Rings}
\author{Yifan Chen, Lingqi Li}
\date{March 2026}

\begin{document}

\maketitle

\begin{abstract}
We study the complex representation ring $R_{\mathbb{C}}(G)$ of a finite group $G$ from two complementary viewpoints. First, after tensoring with a field $\mathbb{F} \supseteq \mathbb{Q}$, the ring becomes a commutative semisimple algebra, and McKay graphs give a convenient matrix model for its multiplication. In this setting, monogenicity is equivalent to the existence of a superfaithful character. Second, over $\mathbb{Z}$ the situation is subtler. We prove a Vandermonde criterion for integral monogenicity and use it to organize several examples. In particular, we discuss finite abelian groups, dihedral groups $D_n$, symmetric groups $S_n$, $A_4$, and $A_5$, and we also record the standard irreducible decomposition of $R_{\mathbb{C}}(\SL(2, \mathbb{F}_q))$.
\end{abstract}

\tableofcontents

\section{Introduction}
For a finite group $G$, the Grothendieck ring $R_{\mathbb{C}}(G)$ of finite-dimensional complex representations is one of the most basic invariants in representation theory. Its additive basis is given by $\Irr_{\mathbb{C}}(G)$, while multiplication is induced by tensor product. After extending scalars from $\mathbb{Z}$ to a field $\mathbb{F}\supseteq \mathbb{Q}$, the resulting algebra becomes much easier to analyze: it is simultaneously diagonalized by the character table, and one may ask whether it is generated by a single element.

The integral ring $R_{\mathbb{C}}(G)$ is more rigid. Even when $R_{\mathbb{C}}(G)\otimes_{\mathbb{Z}}\mathbb{Q}$ is monogenic, the original order over $\mathbb{Z}$ need not be. The main purpose of this note is to arrange these two levels of structure in a single framework and to compare them through examples.

The paper is organized as follows. Section 2 recalls basic facts on characters and on realization over cyclotomic fields. Section 3 introduces McKay graphs and the matrix realization of $R_{\mathbb{C}}(G)$. Section 4 proves that $R_{\mathbb{C}}(G)\otimes_{\mathbb{Z}}\mathbb{F}$ is monogenic if and only if $G$ admits a superfaithful representation, and shows that such a representation always exists. Section 5 studies the index $[\,R_{\mathbb{C}}(G):\mathbb{Z}[\rho]\,]$ and the structure of the additive quotient $R_{\mathbb{C}}(G)/\mathbb{Z}[\rho]$ via the Smith normal form, derives a Vandermonde criterion for monogenicity, and introduces the invariant $\mu(G)$. Section 6 collects examples, beginning with the finite abelian groups, then the dihedral groups $D_n$, the symmetric groups $S_n$, $A_4$, and $A_5$, and ending with the groups $\SL(2,\mathbb{F}_q)$.

\section{Preliminaries}
\subsection{Notation and character tables}
Throughout the paper, $G$ denotes a finite group with conjugacy classes $C_1,\ldots,C_r$ and class representatives $g_1,\ldots,g_r$. We write $\chi_V$ for the character of a representation $V$.

\begin{center}
\begin{tabular}{|l|l|}
\hline
Notation & Meaning \\
\hline
$\mathbb{C}$ & the field of complex numbers \\
$\mathbb{Q}$ & the field of rational numbers \\
$\mathbb{F}$ & a field containing $\mathbb{Q}$ \\
$R_{\mathbb{C}}(G)$ & the complex representation ring of $G$ \\
$\Irr_{\mathbb{C}}(G)$ & the set of irreducible complex representations of $G$ \\
$\Cl(G)$ & the set of conjugacy classes of $G$ \\
$\CF(G)$ & the set of all class functions of $G$ \\
$T_G$ & the character table of $G$, viewed as an $r \times r$ matrix \\
\hline
\end{tabular}
\end{center}

We identify two representations if they are isomorphic. By irreducible character orthogonality, a representation is determined uniquely by its character.

\begin{proposition}\label{prop:characters-determine-representations}
Let $V$ and $W$ be finite-dimensional complex representations of $G$. If $\chi_V(g) = \chi_W(g)$ for every $g\in G$, then $V\cong W$.
\end{proposition}

\begin{proposition}[Orthogonality relations]\label{prop:orthogonality}
Let $\Cl(G)=\{C_i\}_{i=1}^r$, let $\Irr(G)=\{\chi_i\}_{i=1}^r$, and let
$$
T_G = (\chi_i(C_j))_{1\leq i,j\leq r}
$$
be the character table. Set
$$
M = \diag(|C_1|,\ldots,|C_r|).
$$

With this notation,
$$
\frac{1}{|G|}\sum_{g\in G}\chi_i(g)\overline{\chi_j(g)} = \delta_{ij}
$$
and
$$
\frac{1}{|G|}\sum_{i=1}^r\overline{\chi_i(g)}\chi_i(h)
=
\frac{1}{|\conj(g)|}\delta_{\conj(g),\conj(h)},
$$
where $\conj(g)$ denotes the conjugacy class of $g$, and
$$
\delta_{\conj(g),\conj(h)}
=
\begin{cases}
1 & \text{if $g$ is conjugate to $h$},\\
0 & \text{otherwise}.
\end{cases}
$$
The row orthogonality relations can be written as
$$
T_G M T_G^* = |G| I_r.
$$
In particular,
$$
|\det T_G|^2 = \prod_{j = 1}^r \frac{|G|}{|C_j|}.
$$
\end{proposition}

\begin{proposition}\label{prop:class-function-inner-product}
Let $x,y\in \CC^r$, and define
$$
\langle x,y\rangle
=
\frac{1}{|G|}\sum_{i=1}^r |C_i|\overline{x_i}y_i.
$$
Then $\langle-,-\rangle$ defines an inner product on $\CC^r$, with
$$
\{(\chi_i(C_j))_{j=1}^r\}_{i=1}^r
$$
as an orthonormal basis. Moreover, this inner product agrees with the classical inner product of class functions:
$$
\begin{aligned}
\langle (\chi_1(C_i)),(\chi_2(C_i))\rangle
&=
\frac{1}{|G|}\sum_{i=1}^r |C_i|
\overline{\chi_1(C_i)}\chi_2(C_i)\\
&=
\frac{1}{|G|}\sum_{i=1}^r |C_i|
\overline{\chi_1(g_i)}\chi_2(g_i)
=
\langle \chi_1,\chi_2\rangle_G.
\end{aligned}
$$
Unless otherwise specified, any inner product mentioned hereinafter refers to one of the above.
\end{proposition}

\subsection{Realization over the cyclotomic field}
The following standard fact is useful when one wants to regard character values inside a fixed number field.

\begin{theorem}[Cyclotomic realization]\label{thm:cyclotomic-realization}
Let $n = |G|$ and let $k = \mathbb{Q}(\zeta_n)$, where $\zeta_n = e^{2\pi i / n}$. Every irreducible complex representation of $G$ can be realized over $k$. Equivalently, scalar extension induces a bijection
$$
\Irr_k(G) \longrightarrow \Irr_{\mathbb{C}}(G).
$$
\end{theorem}
\begin{proof}[Proof sketch]
This is standard; see \cite{6}. The key point is that every eigenvalue of every group element belongs to $k$, so simple $k[G]$-modules remain absolutely irreducible after scalar extension to $\mathbb{C}$. Comparing the Wedderburn decompositions of $k[G]$ and $\mathbb{C}[G]$ then shows that extension of scalars gives a bijection on irreducible modules.
\end{proof}

\section{McKay Graphs and Matrix Realization}
\subsection{Definitions}
Fix an ordering
$$
\Irr_{\mathbb{C}}(G) = \{V_1,\ldots,V_r\}.
$$

\begin{definition}[McKay graph]
Let $V$ be a representation of $G$. The McKay graph $\Mc(G,V)$ has vertex set $\Irr_{\mathbb{C}}(G)$. There are $n_{ij}$ directed edges from $V_i$ to $V_j$ if $V_j$ occurs with multiplicity $n_{ij}$ in $V\otimes V_i$. That is,
$$
n_{ij}=\dim \operatorname{Hom}_G(V_j,V\otimes V_i)
=\langle \chi_j,\chi_V \cdot \chi_i\rangle_G.
$$
\end{definition}

\begin{definition}[The $\Mc$ homomorphism]
$$
\begin{aligned}
\Mc\colon \CF(G) &\rightarrow M_r(\mathbb{\CC}) \\
\chi &\mapsto [\chi],
\end{aligned}
$$
where
$$
[\chi]_{ij}
=
\langle \chi_j,\chi \cdot \chi_i\rangle_G
=
\frac{1}{|G|}\sum_{g\in G}
\overline{\chi_j(g)}\chi(g)\chi_i(g).
$$
\end{definition}

It is an immediate corollary that if $\chi$ is the character of a representation $V$ of $G$, then $[\chi]$ is the adjacency matrix of $\Mc(G,V)$, the McKay graph of $V$. In this case, $[\chi_V]\in M_r(\ZZ)$, and we simply write $[V]$ instead of $[\chi_V]$.

\begin{proposition}\label{prop:representation-matrix-injective}
If $[V] = [W]$, then $V\cong W$.
\end{proposition}
\begin{proof}
Let $V_1$ be the trivial representation. The first row of $[V]$ records the multiplicities of the irreducible constituents of $V\otimes V_1\cong V$. Hence the first rows of $[V]$ and $[W]$ coincide, so $V$ and $W$ have the same irreducible decomposition.
\end{proof}

\begin{proposition}\label{prop:tensor-product-matrix}
For representations $V$ and $W$ of $G$,
$$
[V\oplus W] = [V] + [W],\qquad
[V\otimes W] = [V][W] = [W][V].
$$
\end{proposition}
\begin{proof}
The direct-sum identity is immediate from the definition of multiplicity. For the tensor-product identity, write
$$
V\otimes V_i\cong \bigoplus_{k=1}^r v_{ik}V_k,\qquad
W\otimes V_k\cong \bigoplus_{j=1}^r w_{kj}V_j.
$$
Then
$$
(V\otimes W)\otimes V_i
\cong W\otimes (V\otimes V_i)
\cong \bigoplus_{k=1}^r v_{ik}(W\otimes V_k),
$$
so the multiplicity of $V_j$ is $\sum_k v_{ik}w_{kj}$. This is exactly the $(i,j)$-entry of $[V][W]$. Since tensor product is commutative up to isomorphism, $[V][W] = [W][V]$.
\end{proof}

\textbf{Remark.} Propositions~\ref{prop:tensor-product-matrix} and
\ref{prop:representation-matrix-injective} can be generalized to class functions by considering class functions as linear combinations of irreducible characters.

Consequently, restricting $\Mc$ to
$R_{\mathbb{C}}(G)\otimes_{\mathbb{Z}}\mathbb{F}\subset \CF(G)$
for every field $\mathbb{F}\supseteq \mathbb{Q}$ gives an
$\FF$-algebra homomorphism
$$
\Mc_{\mathbb{F}}:
R_{\mathbb{C}}(G)\otimes_{\mathbb{Z}}\mathbb{F}
\longrightarrow M_r(\mathbb{F}),\qquad
\sum_{i=1}^r a_i V_i \longmapsto \sum_{i=1}^r a_i [V_i].
$$

\begin{proposition}\label{prop:mckay-injective}
The map $\Mc_{\mathbb{F}}$ is an injective $\FF$-algebra homomorphism.
\end{proposition}
\begin{proof}
This follows from Propositions~\ref{prop:tensor-product-matrix} and
\ref{prop:representation-matrix-injective}.
\end{proof}

\subsection{Simultaneous diagonalization}

\begin{lemma}[Labelling lemma]\label{lemma:labelling}
For any representation $V$ with character $\chi_V$, any irreducible character $\chi_i$, and any $g \in G$,
$$
\chi_V(g)\chi_i(g) = \sum_{j=1}^r [V]_{ij}\,\chi_j(g).
$$
\end{lemma}

\begin{proof}
\begin{align*}
\sum_{j=1}^r [V]_{ij}\chi_j(g)
&=\sum_{j=1}^r
\langle \chi_j,\chi_V \cdot \chi_i\rangle_G \cdot \chi_j(g)\\
&=\frac{1}{|G|}\sum_j\sum_{h\in G}
\overline{\chi_j(h)}\chi(h)\chi_i(h)\chi_j(g)\\
&=\frac{1}{|G|}\sum_{h\in G}
\chi(h)\chi_i(h)\sum_j\overline{\chi_j(h)}\chi_j(g)\\
&=\frac{1}{|G|}\sum_{h\in G}
\chi(h)\chi_i(h)\cdot
\delta_{\operatorname{conj}(g),\operatorname{conj}(h)}
\cdot\frac{|G|}{|\operatorname{conj}(g)|}\\
&=\frac{1}{|G|}\cdot
|\operatorname{conj}(g)|\chi(g)\chi_i(g)
\cdot\frac{|G|}{|\operatorname{conj}(g)|}\\
&=\chi(g)\chi_i(g).
\end{align*}
\end{proof}

\textbf{Remark.} Since $\chi_V(e)=\dim V$ and $\chi_i(e)=\dim V_i$, setting $g=e$ in Lemma~\ref{lemma:labelling} gives
$$
\dim V\cdot \dim V_i = \sum_{j=1}^r [V]_{ij}\,\dim V_j .
$$
Graphically, label each vertex $V_i$ of the McKay graph $\Mc(G,V)$ by its dimension $\dim V_i$. Then, for every vertex $V_i$, the sum of the labels of its out-neighbours, each counted with multiplicity $[V]_{ij}$, equals $\dim V$ times the label of $V_i$. This is the classical dimension relation for McKay graphs.

\textbf{Example.} Let $V$ be the permutation representation of $S_3$, i.e.\ the natural permutation action on the set $\{1,2,3\}$. Its character $\chi_V$ counts fixed points, and one checks that
$$
\chi_V = \chi_{\mathbf{1}} + \chi_{\rho},
$$
where $\mathbf{1}$ denotes the trivial representation and $\rho$ the two-dimensional standard representation; in particular $\dim V = 3$. The irreducible representations of $S_3$ are $\mathbf{1}$, the sign representation $\varepsilon$, and $\rho$. With respect to this ordering, the adjacency matrix of the McKay graph $\Mc(S_3,V)$ is
$$
[V]
=
\begin{pmatrix}
1 & 0 & 1\\
0 & 1 & 1\\
1 & 1 & 2
\end{pmatrix}.
$$
The graph, with each vertex labelled by its dimension, is drawn below; every drawn edge has multiplicity $1$ except the loop at $\rho$, which has multiplicity $2$. At the vertex $\rho$, the sum of the labels of the out-neighbours is
$$
1 + 1 + 2\cdot 2 = 6 = \dim V \cdot \dim \rho,
$$
illustrating the dimension relation.

\begin{center}
\begin{tikzpicture}[
  vertex/.style={circle, draw, minimum size=1.1cm, inner sep=1pt},
  every loop/.style={min distance=7mm, looseness=8}
]
  \node[vertex] (id)  at (0,2)  {$\mathbf{1}$};
  \node[vertex] (eps) at (4,2)  {$\varepsilon$};
  \node[vertex] (rho) at (2,0)  {$\rho$};
  \node at (0,1.05)  {\footnotesize $\dim 1$};
  \node at (4,1.05)  {\footnotesize $\dim 1$};
  \node at (2,-0.88) {\footnotesize $\dim 2$};

  \draw[->] (id)  edge[loop left]  (id);
  \draw[->] (eps) edge[loop right] (eps);
  \draw[->] (rho) edge[loop below] node[below] {$2$} (rho);

  \draw[->] (id)  to[bend left=15]  (rho);
  \draw[->] (rho) to[bend left=15]  (id);
  \draw[->] (eps) to[bend right=15] (rho);
  \draw[->] (rho) to[bend right=15] (eps);
\end{tikzpicture}
\end{center}

\begin{theorem}[Diagonalization theorem]\label{thm:diagonalization}
For every representation $V$ of $G$,
$$
[V] T_G = T_G \diag(\chi_V(g_1),\ldots,\chi_V(g_r)),
$$
equivalently
$$
T_G^{-1}[V]T_G = \diag(\chi_V(g_1),\ldots,\chi_V(g_r)).
$$
Thus every matrix in
$\Mc_{\mathbb{F}}(R_{\mathbb{C}}(G)\otimes_{\mathbb{Z}}\mathbb{F})$
is diagonalizable, and its eigenvalues are the values of the corresponding character on the conjugacy classes.
\end{theorem}
\begin{proof}
By Lemma~\ref{lemma:labelling}, for each $i$ and each class representative $g_j$,
$$
\chi_V(g_j)\,\chi_i(g_j) = \sum_{k=1}^r [V]_{ik}\,\chi_k(g_j).
$$
The right-hand side is the $(i,j)$-entry of the product $[V]\,T_G$, while the left-hand side is the $(i,j)$-entry of $T_G\,\diag(\chi_V(g_1),\ldots,\chi_V(g_r))$. Hence
$$
[V]\,T_G = T_G\,\diag(\chi_V(g_1),\ldots,\chi_V(g_r)).
$$
Since $T_G$ is invertible by Proposition~\ref{prop:orthogonality}, multiplying both sides on the left by $T_G^{-1}$ yields the equivalent diagonal form. The final assertion follows by linearity, since $\Mc_{\mathbb{F}}$ is an algebra homomorphism (Proposition~\ref{prop:mckay-injective}).
\end{proof}

\section{Monogenicity over Fields of Characteristic Zero}
For a field $\mathbb{F} \supseteq \mathbb{Q}$, define
$$
A_{\mathbb{F}}(G) \coloneqq
R_{\mathbb{C}}(G)\otimes_{\mathbb{Z}}\mathbb{F}.
$$
We write characters and representations interchangeably inside $A_{\mathbb{F}}(G)$.

\begin{definition}[Superfaithful representation]
A representation $V$ of $G$ is called \emph{superfaithful} if its character takes distinct values on distinct conjugacy classes. Equivalently, the numbers $\chi_V(g_1),\ldots,\chi_V(g_r)$ are pairwise distinct.
\end{definition}

\begin{lemma}\label{lem:field-monogenicity}
Let $V$ be a representation of $G$. The following are equivalent.
\begin{enumerate}
\item $A_{\mathbb{F}}(G) = \mathbb{F}[V]$.
\item $V$ is superfaithful.
\end{enumerate}
\end{lemma}
\begin{proof}
If $V$ is superfaithful, then by Theorem~\ref{thm:diagonalization} the matrix $[V]$ has $r$ distinct eigenvalues. Hence its minimal polynomial has degree $r$, so
$$
I,[V],[V]^2,\ldots,[V]^{r-1}
$$
are linearly independent. Since $A_{\mathbb{F}}(G)$ has dimension $r$ over $\mathbb{F}$, they form a basis, and therefore $A_{\mathbb{F}}(G) = \mathbb{F}[V]$.

Conversely, if $A_{\mathbb{F}}(G) = \mathbb{F}[V]$, then the powers of $[V]$ span an $r$-dimensional commutative algebra. So the minimal polynomial of $[V]$ has degree $r$. By Theorem~\ref{thm:diagonalization}, $[V]$ is diagonalizable, hence it must have $r$ distinct eigenvalues. These eigenvalues are exactly $\chi_V(g_1),\ldots,\chi_V(g_r)$.
\end{proof}

To prove that such representations always exist, we isolate a linear-algebra lemma.

\begin{lemma}\label{lemma:distinct-coordinates}
Let $A \in \GL_r(\mathbb{C})$. Then there exists $\mathbf{x} \in \mathbb{N}^r$ such that the $r$ coordinates of $A\mathbf{x}$ are pairwise distinct.
\end{lemma}
\begin{proof}
Consider the polynomial
$$
\Van_A(\mathbf{x}) \coloneqq
\prod_{1\leq i<j\leq r} ((A\mathbf{x})_j - (A\mathbf{x})_i)
\in \mathbb{C}[x_1,\ldots,x_r].
$$
If $\Van_A$ vanished on all of $\mathbb{N}^r$, then by induction on $r$ it would be the zero polynomial. But if
$$
\mathbf{y} = A^{-1}(1,2,\ldots,r)^t,
$$
then
$$
\Van_A(\mathbf{y})
=
\prod_{1\leq i<j\leq r} (j-i) \neq 0,
$$
which is impossible. Hence $\Van_A$ does not vanish identically on $\mathbb{N}^r$, and therefore some $\mathbf{x}\in\mathbb{N}^r$ gives pairwise distinct coordinates.
\end{proof}

\begin{theorem}[Existence of superfaithful representations]\label{thm:superfaithful-existence}
Every finite group admits a superfaithful complex representation. Consequently, for every field $\mathbb{F}\supseteq\mathbb{Q}$,
$$
A_{\mathbb{F}}(G)\cong \mathbb{F}[x]/(f(x)),
$$
where $f$ is the minimal polynomial of a superfaithful representation $V$; explicitly,
$$
f(x)=\prod_{j=1}^{r}\bigl(x-\chi_V(g_j)\bigr),
$$
so that $f$ is a squarefree polynomial of degree $r$ whose roots are the values of $\chi_V$ on the conjugacy classes (indeed $f\in\mathbb{Z}[x]$, being the minimal polynomial of the integral matrix $[V]$). In particular, for $\mathbb{F}=\mathbb{C}$ we have $A_{\mathbb{C}}(G)\cong\mathbb{C}^r$, since $f$ splits into $r$ distinct linear factors over $\mathbb{C}$.
\end{theorem}
\begin{proof}
Let $T_G$ be the character table of $G$. Since $T_G$ is invertible, so is its transpose $T_G^t$, and Lemma~\ref{lemma:distinct-coordinates} yields
$\mathbf{x} = (x_1,\ldots,x_r)^t \in \mathbb{N}^r$
such that the entries of $T_G^t\mathbf{x}$ are pairwise distinct. Now set
$$
V = \bigoplus_{i=1}^r x_i V_i.
$$
The value of $\chi_V$ on the class of $g_j$ is exactly the $j$-th entry of $T_G^t\mathbf{x}$:
$$
\chi_V(g_j)
=
\sum_{i=1}^{r} x_i\,\chi_i(g_j)
=
(T_G^t \mathbf{x})_j .
$$
Hence $V$ is superfaithful.

Now $A_{\mathbb{F}}(G)=\mathbb{F}[V]$ by Lemma~\ref{lem:field-monogenicity}. By Theorem~\ref{thm:diagonalization}, $[V]$ is diagonalizable with eigenvalues $\chi_V(g_1),\ldots,\chi_V(g_r)$, which are pairwise distinct, so the minimal polynomial of $V$ is
$$
f(x)=\prod_{j=1}^{r}\bigl(x-\chi_V(g_j)\bigr),
$$
a squarefree polynomial of degree $r$. Therefore $A_{\mathbb{F}}(G)\cong\mathbb{F}[x]/(f(x))$.
\end{proof}

\begin{proposition}\label{prop:character-table-from-mckay}
Let $V$ be a superfaithful representation of $G$, and suppose the sizes
$|C_1|,\ldots,|C_r|$ of the conjugacy classes of $G$ are known. Then the
character table $T_G$ is determined, with the conjugacy classes labelled by
the eigenvalues $\chi_V(g_j)$ of $[V]$, by the McKay adjacency matrix $[V]$
together with the class sizes.
\end{proposition}

\begin{proof}
By Theorem~\ref{thm:diagonalization},
$$
[V]\,T_G = T_G\,\diag\!\bigl(\chi_V(g_1),\ldots,\chi_V(g_r)\bigr),
$$
so the eigenvalues of $[V]$ are exactly the values
$\chi_V(g_1),\ldots,\chi_V(g_r)$. Since $V$ is superfaithful these values are
pairwise distinct, hence every eigenspace of $[V]$ is one-dimensional and
each right eigenvector is determined up to a scalar. The $j$-th column of
$T_G$, namely the vector $\bigl(\chi_i(g_j)\bigr)_{i=1}^{r}$, is a right
eigenvector of $[V]$ with eigenvalue $\chi_V(g_j)$; consequently $[V]$
determines the columns of $T_G$ up to scaling, each column being indexed by
its eigenvalue.

It remains to fix the scalars. Column orthogonality
(Proposition~\ref{prop:orthogonality}) gives
$$
\sum_{i=1}^{r}\bigl|\chi_i(g_j)\bigr|^2 = \frac{|G|}{|C_j|},
$$
and $|G|=\sum_{j=1}^{r}|C_j|$, so the squared length of the $j$-th column is
prescribed by the known class sizes; this determines the modulus of the
scalar. The argument is fixed by the trivial character: taking the trivial
representation to be the distinguished vertex $V_1$ of the McKay graph, one
has $\chi_1(g_j)=1$ for every $j$, so each column is normalized by requiring
its first entry to be $1$. Thus $T_G$ is completely determined.
\end{proof}

\textbf{Remark.} In this sense a superfaithful representation is a strong invariant: its McKay
matrix, together with the class sizes, encodes the entire character table.
Superfaithfulness is precisely what guarantees that the eigenvalues of $[V]$
separate the conjugacy classes, so that each class is recovered as an
individual one-dimensional eigenspace.

\section{Integral Monogenicity and a Vandermonde Criterion}
For a tuple $\mathbf{a} = (a_1,\ldots,a_r)$, define its Vandermonde product by
$$
\Van(\mathbf{a}) \coloneqq \prod_{1\leq i<j\leq r} (a_j - a_i).
$$
For $\rho \in R_{\mathbb{C}}(G)$, we abbreviate
$$
\Van(\rho) \coloneqq \Van\big(\chi_{\rho}(g_1),\ldots,\chi_{\rho}(g_r)\big).
$$

\begin{theorem}[Structure of the quotient group]\label{thm:snf}
For $\rho\in R_{\mathbb{C}}(G)$, write $\rho^{k-1}=\sum_{i=1}^{r}a_{i,k}\,\chi_i$ ($a_{i,k}\in\mathbb{Z}$) and set $A_\rho=(a_{i,k})\in M_r(\mathbb{Z})$.
\begin{enumerate}
\item If $\rho$ is superfaithful, then $\mathbb{Z}[\rho]$ has full rank $r$ in $R_{\mathbb{C}}(G)$ and
$$
[\,R_{\mathbb{C}}(G):\mathbb{Z}[\rho]\,]=|\det A_\rho|\neq 0 .
$$
If $\rho$ is not superfaithful, then $\mathbb{Z}[\rho]$ has rank $<r$, the index is infinite, and $\det A_\rho=0$.
\item If $\rho$ is superfaithful, there exist positive integers $d_1\mid d_2\mid\cdots\mid d_r$ such that, as additive abelian groups,
$$
R_{\mathbb{C}}(G)/\mathbb{Z}[\rho]\cong\mathbb{Z}/d_1\mathbb{Z}\oplus\cdots\oplus\mathbb{Z}/d_r\mathbb{Z}
\qquad\text{and}\qquad
|\det A_\rho|=d_1d_2\cdots d_r .
$$
\end{enumerate}
\end{theorem}
\begin{proof}
Since $\rho$ is integral over $\mathbb{Z}$, its minimal polynomial is monic with integer coefficients, so $\mathbb{Z}[\rho]$ is the $\mathbb{Z}$-span of $\{1,\rho,\ldots,\rho^{r-1}\}$; the columns of $A_\rho$ are their coordinate vectors in the basis $\{\chi_1,\ldots,\chi_r\}$. Thus $\mathbb{Z}[\rho]$ is the sublattice of $R_{\mathbb{C}}(G)\cong\mathbb{Z}^r$ generated by the columns of $A_\rho$. The rank of this sublattice equals the degree of the minimal polynomial of $\rho$, which is $r$ precisely when $\rho$ is superfaithful (Lemma~\ref{lem:field-monogenicity}). This proves (1): in the full-rank case the index equals $|\det A_\rho|\neq 0$, while in the rank-deficient case the index is infinite and $\det A_\rho=0$.

For (2), in the superfaithful case the Smith normal form gives $P,Q\in\GL_r(\mathbb{Z})$ with $PA_\rho Q=\diag(d_1,\ldots,d_r)$ for positive integers $d_1\mid\cdots\mid d_r$; equivalently, there are $\mathbb{Z}$-bases $\{\beta_1,\ldots,\beta_r\}$ of $\mathbb{Z}[\rho]$ and $\{\gamma_1,\ldots,\gamma_r\}$ of $R_{\mathbb{C}}(G)$ with $\beta_i=d_i\gamma_i$. Hence, as additive abelian groups,
$$
R_{\mathbb{C}}(G)/\mathbb{Z}[\rho]\cong\bigoplus_{i=1}^{r}\mathbb{Z}/d_i\mathbb{Z}
\qquad\text{and}\qquad
|\det A_\rho|=\prod_{i=1}^{r}d_i .
$$
\end{proof}

\begin{theorem}[Power-basis criterion]\label{thm:power-basis}
For $\rho\in R_{\mathbb{C}}(G)$,
$$
R_{\mathbb{C}}(G)=\mathbb{Z}[\rho]
\iff
|\Van(\rho)|=|\det T_G|=\sqrt{\prod_{j=1}^{r}\frac{|G|}{|C_j|}} .
$$
In this case $\rho$ is superfaithful and $\{1,\rho,\ldots,\rho^{r-1}\}$ is a $\mathbb{Z}$-basis of $R_{\mathbb{C}}(G)$.
\end{theorem}
\begin{proof}
By Theorem~\ref{thm:snf}, $R_{\mathbb{C}}(G)=\mathbb{Z}[\rho]$ iff $|\det A_\rho|=1$. Evaluating $\rho^{k-1}=\sum_i a_{i,k}\chi_i$ at $g_j$ gives $V=T_G^{\,t}A_\rho$, where $V=(\chi_\rho(g_j)^{k-1})$ is the Vandermonde matrix, so $\Van(\rho)=\det T_G\cdot\det A_\rho$; thus $|\det A_\rho|=|\Van(\rho)|/|\det T_G|$, and $|\det A_\rho|=1$ iff $|\Van(\rho)|=|\det T_G|$. Together with $|\det T_G|^2=\prod_j |G|/|C_j|$ (Proposition~\ref{prop:orthogonality}), this proves the criterion; the last clause is Theorem~\ref{thm:snf}(1).
\end{proof}

\begin{definition}\label{def:mu}
Define
$$
\mu(G)\coloneqq\min_{\substack{\rho\in R_{\mathbb{C}}(G)\\ \rho\ \text{superfaithful}}} |\det A_\rho| .
$$
\end{definition}

\begin{corollary}\label{cor:monogenic}
The ring $R_{\mathbb{C}}(G)$ is monogenic over $\mathbb{Z}$ if and only if $\mu(G)=1$.
\end{corollary}
\begin{proof}
For superfaithful $\rho$ the number $|\det A_\rho|$ is a positive integer, so $\mu(G)\ge 1$. By Theorem~\ref{thm:power-basis}, $R_{\mathbb{C}}(G)$ is monogenic iff $R_{\mathbb{C}}(G)=\mathbb{Z}[\rho]$ for some $\rho$, iff $|\det A_\rho|=1$ for some superfaithful $\rho$, i.e. iff $\mu(G)=1$.
\end{proof}

\section{Examples}

\subsection{Finite abelian groups}
Let $A$ be a finite abelian group. Every irreducible complex representation of $A$ is one-dimensional, and the irreducible characters of $A$ form its character group $\widehat A=\operatorname{Hom}(A,\mathbb{C}^{\times})$, which is (non-canonically) isomorphic to $A$. Under tensor product the representation ring is the group ring of $\widehat A$:
$$
R_{\mathbb{C}}(A)\cong\mathbb{Z}[\widehat A]\cong\mathbb{Z}[A].
$$
Concretely, if $A\cong \mathbb{Z}/n_1\mathbb{Z}\times\cdots\times \mathbb{Z}/n_s\mathbb{Z}$, then
$$
R_{\mathbb{C}}(A)\cong \mathbb{Z}[x_1,\ldots,x_s]/(x_1^{n_1}-1,\ldots,x_s^{n_s}-1),
$$
which completely determines $R_{\mathbb{C}}(A)$ in terms of $A$; see \cite{6}. The monogenicity question is answered by the same description: $R_{\mathbb{C}}(A)$ is monogenic if and only if $A$ is cyclic. Equivalently, $\mu(A)=1$ if $A$ is cyclic and $\mu(A)>1$ if $A$ is non-cyclic. Indeed, if $A$ is cyclic then $R_{\mathbb{C}}(A)\cong\mathbb{Z}[x]/(x^n-1)$ is generated by $x$, so $\mu(A)=1$; if $A$ is non-cyclic, the explicit product structure above shows directly that no single element generates the ring (for instance, $A=\mathbb{Z}/2\mathbb{Z}\times\mathbb{Z}/2\mathbb{Z}$ gives $\mathbb{Z}[x,y]/(x^2-1,y^2-1)$, which is not monogenic), so $\mu(A)>1$.

\subsection{Dihedral groups $D_n$}
We next consider the dihedral groups, the simplest non-abelian groups and the closest relatives of the abelian case just treated. Let
$$
D_n = \langle r,s \mid r^n = s^2 = 1,\; srs = r^{-1} \rangle
$$
be the dihedral group of order $2n$. Its conjugacy classes are: the class $\{1\}$; the classes $\{r^j,r^{-j}\}$ of pairs of nontrivial rotations; and the reflections, which form a single class $\{sr^j:0\le j<n\}$ when $n$ is odd and the two classes $\{sr^{2j}\}$ and $\{sr^{2j+1}\}$ when $n$ is even. The irreducible characters are given by the following tables; for the standard facts used here see \cite{5,2}.

If $n$ is odd, write $m=(n-1)/2$. Then $D_n$ has two linear characters and $m$ characters of degree $2$, with character table
$$
\begin{array}{c|cccccc}
 & 1 & s & r & r^2 & \cdots & r^{m} \\ \hline
1 & 1 & 1 & 1 & 1 & \cdots & 1 \\
\varepsilon & 1 & -1 & 1 & 1 & \cdots & 1 \\
\rho_1 & 2 & 0 & 2\cos\frac{2\pi}{n} & 2\cos\frac{4\pi}{n} & \cdots & 2\cos\frac{2m\pi}{n} \\
\rho_2 & 2 & 0 & 2\cos\frac{4\pi}{n} & 2\cos\frac{8\pi}{n} & \cdots & 2\cos\frac{4m\pi}{n} \\
\vdots & \vdots & \vdots & \vdots & \vdots & & \vdots \\
\rho_m & 2 & 0 & 2\cos\frac{2m\pi}{n} & 2\cos\frac{4m\pi}{n} & \cdots & 2\cos\frac{2m^2\pi}{n}
\end{array}
$$
The columns are indexed by the class representatives $1,s,r,r^2,\ldots,r^m$; the class of $s$ has size $n$, and the class of $r^j$ has size $2$ for $1\le j\le m$.

If $n=2m$ is even, then $D_n$ has four linear characters $1,\alpha,\beta,\alpha\beta$ and $m-1$ characters of degree $2$, with character table
$$
\begin{array}{c|ccccccc}
 & 1 & r^m & s & sr & r & \cdots & r^{m-1} \\ \hline
1 & 1 & 1 & 1 & 1 & 1 & \cdots & 1 \\
\alpha & 1 & 1 & -1 & -1 & 1 & \cdots & 1 \\
\beta & 1 & (-1)^m & 1 & -1 & -1 & \cdots & (-1)^{m-1} \\
\alpha\beta & 1 & (-1)^m & -1 & 1 & -1 & \cdots & (-1)^{m-1} \\
\rho_1 & 2 & -2 & 0 & 0 & 2\cos\frac{2\pi}{n} & \cdots & 2\cos\frac{2(m-1)\pi}{n} \\
\rho_2 & 2 & 2 & 0 & 0 & 2\cos\frac{4\pi}{n} & \cdots & 2\cos\frac{4(m-1)\pi}{n} \\
\vdots & \vdots & \vdots & \vdots & \vdots & \vdots & & \vdots \\
\rho_{m-1} & 2 & 2(-1)^{m-1} & 0 & 0 & 2\cos\frac{2(m-1)\pi}{n} & \cdots & 2\cos\frac{2(m-1)^2\pi}{n}
\end{array}
$$
The columns are indexed by the class representatives $1,r^m,s,sr,r,\ldots,r^{m-1}$; the classes of $s$ and $sr$ each have size $m$, and the class of $r^j$ has size $2$ for $1\le j\le m-1$.

To state the multiplication rule we extend the notation to all integer subscripts by setting $\rho_{k+n}=\rho_k$ and $\rho_{-k}=\rho_k$ (so, in particular, $\rho_{n-k}=\rho_k$). The two-dimensional characters then multiply according to
$$
\rho_i \rho_j = \rho_{i+j} + \rho_{|i-j|},
$$
where the right-hand side is read with this convention and hence always lies among the characters already defined. The remaining conventions are $\rho_0 = 1+\varepsilon$ ($n$ odd) and $\rho_0 = 1+\alpha$, $\rho_m = \beta+\alpha\beta$ ($n=2m$); moreover $\varepsilon\rho_k=\rho_k$, $\alpha\rho_k=\rho_k$, and $\beta\rho_k=\rho_{m-k}$.

\begin{theorem}\label{thm:dihedral-integral-monogenicity}
For the dihedral group $D_n$, we have $\mu(D_n)=1$ if $n$ is odd and $\mu(D_n)>1$ if $n$ is even; in particular, $R_{\mathbb{C}}(D_n)$ is monogenic if and only if $n$ is odd.
\end{theorem}
\begin{proof}
Assume first that $n$ is odd and let $\rho = \rho_1$ be the usual two-dimensional reflection representation. We first recover $\varepsilon$ from $\rho$. Let $T_n$ be the Chebyshev polynomial of the first kind. For a rotation $r^j$, one has
$$
\chi_{\rho}(r^j)
=
2\cos\left(\frac{2\pi j}{n}\right),
$$
so
$$
2T_n\left(\frac{\chi_{\rho}(r^j)}{2}\right)-1 = 1.
$$
For every reflection $sr^j$, the value of $\chi_{\rho}$ is 0, and because $n$ is odd,
$$
2T_n(0)-1 = -1.
$$
Hence
$$
\varepsilon = 2T_n\left(\frac{\rho}{2}\right)-1 \in \mathbb{Z}[\rho].
$$

Now $\rho_0=1+\varepsilon\in\mathbb{Z}[\rho]$. Using the recurrence
$$
\rho\,\rho_k = \rho_{k+1} + \rho_{k-1}
\qquad (1\le k\le m),
$$
together with the convention $\rho_{n-k}=\rho_k$, we deduce inductively that every $\rho_k$ belongs to $\mathbb{Z}[\rho]$. Therefore $R_{\mathbb{C}}(D_n) = \mathbb{Z}[\rho]$, and $\mu(D_n)=1$.

Now let $n=2m$ be even and suppose that $R_{\mathbb{C}}(D_n) = \mathbb{Z}[\gamma]$. Consider the four conjugacy classes represented by $1, r^m, s$, and $sr$, and write
$$
a = \chi_{\gamma}(1),\quad
b = \chi_{\gamma}(r^m),\quad
c = \chi_{\gamma}(s),\quad
d = \chi_{\gamma}(sr).
$$
Because all irreducible characters of $D_n$ take integer values on these four classes, the numbers $a,b,c,d$ are integers. Moreover, they all have the same parity: the one-dimensional characters contribute only $\pm 1$, while every two-dimensional character contributes an even number at 1 and $r^m$ and contributes 0 at the reflections. Since $\gamma$ must be superfaithful by Theorem~\ref{thm:power-basis}, the four integers $a,b,c,d$ are pairwise distinct.

Let $\alpha$ be the sign character which is 1 on rotations and $-1$ on reflections. Because $\alpha \in \mathbb{Z}[\gamma]$, there is a polynomial $p(x)\in\mathbb{Z}[x]$ such that
$$
p(a) = p(b) = 1,\qquad p(c) = p(d) = -1.
$$
Hence, for every $x\in\{a,b\}$ and $y\in\{c,d\}$, the integer $x-y$ divides
$$
p(x) - p(y) = 2.
$$
But $x-y$ is even and nonzero, so necessarily $|x-y|=2$. Therefore
$$
\{c,d\} = \{a-2,a+2\} = \{b-2,b+2\},
$$
which forces $a=b$, a contradiction. Thus $\mu(D_n)>1$ when $n$ is even.
\end{proof}

\subsection{Symmetric groups}
The symmetric groups provide a large supply of non-monogenic integral character rings. Although the asymptotic behaviour of the partition function $p(n)$ is classical --- the Hardy--Ramanujan formula \cite{4} --- the proofs below deliberately use only elementary estimates, and together they yield the complete result: $\mu(S_n)=1$ precisely for $n<4$, and $\mu(S_n)>1$ for every $n\ge 4$.

We begin with a standard lower bound on $p(n)$.

\begin{lemma}\label{lem:pn-bound}
Let $p(n)$ denote the number of partitions of $n$. Then
$$
p(n) \ge 2^{\lfloor \sqrt{n} \rfloor - 1} \qquad (n\in\mathbb{N}).
$$
\end{lemma}
\begin{proof}
Let $k = \lfloor \sqrt{n} \rfloor$. For each subset $S\subseteq \{2,3,\ldots,k\}$, form a partition of $n$ by taking the elements of $S$ as parts and appending enough copies of $1$ to reach the total sum $n$. This is well defined because
$$
\sum_{i=2}^k i = \frac{k(k+1)}{2} - 1 \le n.
$$
Distinct subsets give distinct partitions, since the set of parts strictly greater than $1$ is exactly $S$; hence
$$
p(n) \ge 2^{k-1} = 2^{\lfloor \sqrt{n} \rfloor - 1}.
$$
\end{proof}

\begin{lemma}\label{lem:factorial-bound}
Let $r = p(n)$. If $r \ge 360$, then
$$
\prod_{k=1}^{r-1} k! > (n!)^{r/2}.
$$
\end{lemma}
\begin{proof}
We first bound $n$ in terms of $r$. By Lemma~\ref{lem:pn-bound},
$$
r \ge 2^{\lfloor\sqrt n\rfloor - 1} \ge 2^{\sqrt n - 2},
$$
hence
$$
\sqrt n \le \frac{\ln r}{\ln 2} + 2 \le \left(\frac{1}{\ln 2} + \frac{2}{\ln 100}\right)\ln r = c\ln r,
\qquad c = \frac{1}{\ln 2} + \frac{2}{\ln 100} < 1.877,
$$
where the second inequality uses $r \ge 360 > 100$. Thus
$$
n \le c^2 (\ln r)^2.
$$

For the right-hand side of the desired inequality we use the elementary bound $n! \le n (n/e)^n$. Taking logarithms and applying the estimate just obtained yields
$$
\ln\left((n!)^{r/2}\right) \le \ln 2 \cdot r + r\ln\ln r + 2(\ln 2)\, r\,(\ln r)^2 + c^2\, r\,(\ln r)^2 \ln\ln r.
$$
For the left-hand side,
$$
\ln\left(\prod_{k=1}^{r-1} k!\right) = \sum_{k=1}^{r-1} \ln(k!) = \sum_{m=1}^{r-1} (r-m)\ln m.
$$
Using the integral estimates
$$
\sum_{m=1}^{r} \ln m \ge \int_1^r \ln x\,dx = r\ln r - r + 1
$$
and
$$
\sum_{m=1}^{r} m\ln m \le \int_1^{r+1} x\ln x\,dx < \frac{1}{2} r^2 \ln r + r\ln r + \frac{1}{2}\ln r - \frac{6}{25}r^2
\qquad (r \ge 100),
$$
we obtain
$$
\ln\left(\prod_{k=1}^{r-1} k!\right) > \frac{1}{2} r^2 \ln r + r - \frac{1}{2}\ln r - r\ln r - \frac{19}{25} r^2.
$$
Subtracting the bound for the right-hand side gives
$$
\ln\left(\prod_{k=1}^{r-1} k!\right) - \ln\left((n!)^{r/2}\right) > r^2 \ln r \cdot g(r),
$$
where
$$
g(r) = \frac{1}{2} - \frac{19}{25\ln r} - \frac{2}{r} - \frac{2\ln 2\,\ln r}{r} - \frac{c^2(\ln r)^2}{r}.
$$
The functions $(\ln r)/r$ and $(\ln r)^2/r$ are decreasing for $r > e^2$, so $g(r)$ is increasing for $r \ge 100$. Finally,
$$
g(360) \approx 0.0036 > 0,
$$
and therefore $g(r) > 0$ for every $r \ge 360$. This proves the lemma.
\end{proof}

\begin{lemma}[Integrality of the characters of $S_n$]\label{lem:Sn-int}
Every irreducible complex character of $S_n$ takes values in $\mathbb{Z}$; equivalently, the character table $T_{S_n}$ has integer entries. Consequently, every virtual character of $S_n$ takes integer values on every conjugacy class.
\end{lemma}
\begin{proof}
See \cite[Section 13.1, Corollary 1]{6}.
\end{proof}

\begin{proposition}\label{prop:Sn-geq18}
For $n \ge 18$, we have $\mu(S_n) > 1$.
\end{proposition}
\begin{proof}
Let $r = p(n)$. By Lemma~\ref{lem:Sn-int}, the values of a superfaithful $\rho$ on the conjugacy classes are pairwise distinct integers $a_1,\ldots,a_r$, so
$$
|\Van(\rho)| = \prod_{1\le i<j\le r} |a_j - a_i| \ge \prod_{k=1}^{r-1} k!,
$$
the minimum being attained by consecutive integers. Since $p(18)=385$ and $p(n)$ is increasing, $r \ge 385 > 360$ for $n \ge 18$, so Lemma~\ref{lem:factorial-bound} gives
$$
\prod_{k=1}^{r-1} k! > (n!)^{r/2}
= \sqrt{\prod_{j=1}^r |S_n|}
> \sqrt{\prod_{j=1}^r \frac{|S_n|}{|C_j|}}
= |\det T_{S_n}|.
$$
Thus $|\Van(\rho)| > |\det T_{S_n}|$ for every superfaithful $\rho$, whence
$$
\mu(S_n)=\min_{\rho}\frac{|\Van(\rho)|}{|\det T_{S_n}|}>1 .
$$
\end{proof}

\begin{proposition}\label{prop:Sn-mid}
For $4 \le n \le 17$, we have $\mu(S_n) > 1$.
\end{proposition}
\begin{proof}
Let $r=p(n)$ and put
$$
P(r) \coloneqq \prod_{k=1}^{r-1} k!,\qquad
\Delta_n \coloneqq |\det T_{S_n}| = \sqrt{\prod_{j=1}^{r} \frac{|S_n|}{|C_j|}},
$$
the last equality being Proposition~\ref{prop:orthogonality}. By Lemma~\ref{lem:Sn-int}, a superfaithful $\rho$ has pairwise distinct integer values $a_1,\ldots,a_r$, so $|\Van(\rho)|=\prod_{i<j}|a_j-a_i|\ge P(r)$. Hence
$$
\mu(S_n)=\min_{\rho}\frac{|\Van(\rho)|}{\Delta_n}\ge\frac{P(r)}{\Delta_n}.
$$
Writing the conjugacy classes of $S_n$ as indexed by partitions $\lambda\vdash n$ and setting $z_\lambda=\prod_i i^{m_i(\lambda)}m_i(\lambda)!$, where $m_i(\lambda)$ is the multiplicity of $i$ as a part of $\lambda$, we have $|C_\lambda|=n!/z_\lambda$, so $\Delta_n^2=\prod_{\lambda\vdash n}z_\lambda$. The following table lists $\log_{10}\!\left(P(r)/\Delta_n\right)$ (computed in exact integer arithmetic, logarithms rounded to six decimals):
$$
\begin{array}{c|r|r}
n & r=p(n) & \log_{10}\!\left(\dfrac{P(r)}{\Delta_n}\right)\\
\hline
4  & 5   & 0.477121\\
5  & 7   & 3.936514\\
6  & 11  & 20.825417\\
7  & 15  & 53.838138\\
8  & 22  & 156.786235\\
9  & 30  & 354.156639\\
10 & 42  & 827.722150\\
11 & 56  & 1674.624862\\
12 & 77  & 3589.855274\\
13 & 101 & 6796.190095\\
14 & 135 & 13321.426441\\
15 & 176 & 24467.968658\\
16 & 231 & 45365.280609\\
17 & 297 & 79890.169547
\end{array}
$$
Every entry is positive, so $P(r)/\Delta_n > 1$ for every $4 \le n \le 17$, and therefore $\mu(S_n) > 1$.
\end{proof}

\begin{proposition}\label{prop:Sn-small}
We have $\mu(S_1)=\mu(S_2)=\mu(S_3)=1$; explicitly,
$$
R_{\mathbb{C}}(S_1) \cong \mathbb{Z},\qquad
R_{\mathbb{C}}(S_2) \cong \mathbb{Z}[x]/(x^2-1),\qquad
R_{\mathbb{C}}(S_3) \cong R_{\mathbb{C}}(D_3) = \mathbb{Z}[\rho_1],
$$
where $\rho_1$ is the two-dimensional reflection representation of $D_3$.
\end{proposition}
\begin{proof}
The group $S_1$ is trivial, so $R_{\mathbb{C}}(S_1)=\mathbb{Z}$ and $\mu(S_1)=1$. The group $S_2$ is cyclic of order $2$, with irreducibles the trivial character $1$ and the sign character $\varepsilon$ satisfying $\varepsilon^2=1$; hence $R_{\mathbb{C}}(S_2)=\mathbb{Z}[\varepsilon]\cong\mathbb{Z}[x]/(x^2-1)$ and $\mu(S_2)=1$. Finally $S_3\cong D_3$ with $3$ odd, so Theorem~\ref{thm:dihedral-integral-monogenicity} gives $\mu(D_3)=1$, i.e. $R_{\mathbb{C}}(S_3)=R_{\mathbb{C}}(D_3)=\mathbb{Z}[\rho_1]$, and $\mu(S_3)=1$.
\end{proof}

\begin{theorem}\label{thm:Sn-main}
We have $\mu(S_n)=1$ if $n<4$ and $\mu(S_n)>1$ if $n\ge 4$; in particular, $R_{\mathbb{C}}(S_n)$ is monogenic over $\mathbb{Z}$ if and only if $n<4$.
\end{theorem}
\begin{proof}
Immediate from Propositions~\ref{prop:Sn-geq18}, \ref{prop:Sn-mid}, and \ref{prop:Sn-small}.
\end{proof}

\subsection{$A_4$}
We next treat the alternating group $A_4$, of order $12$. Although $A_4$ is small, deciding the monogenicity of its character ring is more delicate than for the groups above: its irreducible characters take values in $\mathbb{Z}[\omega]$, $\omega=e^{2\pi i/3}$, rather than in $\mathbb{Z}$, so the elementary integral estimates used in the preceding sections do not apply and a separate ad hoc argument is needed. This illustrates that deciding monogenicity can already be difficult for groups of small order. For the ordinary character table of $A_4$ and the basic representation-theoretic facts used below, see, for example, \cite{5}.

Let $C_1,C_2,C_3,C_4$ be the conjugacy classes of $A_4$, where $C_1 = \{1\}$, $C_2$ is the class of double transpositions, and $C_3,C_4$ are the two classes of 3-cycles. Their sizes are $1,3,4,4$. If we write $\omega = e^{2\pi i/3}$, then the irreducible character table is
$$
\begin{array}{c|cccc}
 & C_1 & C_2 & C_3 & C_4 \\ \hline
1 & 1 & 1 & 1 & 1 \\
\psi & 3 & -1 & 0 & 0 \\
\lambda & 1 & 1 & \omega & \omega^2 \\
\overline{\lambda} & 1 & 1 & \omega^2 & \omega
\end{array}
$$

\begin{theorem}\label{thm:a4-not-monogenic}
We have $\mu(A_4)>1$; in particular, the ring $R_{\mathbb{C}}(A_4)$ is not monogenic over $\mathbb{Z}$.
\end{theorem}
\begin{proof}
Assume that $R_{\mathbb{C}}(A_4) = \mathbb{Z}[\rho]$, and write
$$
\chi_{\rho}(C_1) = p,\quad
\chi_{\rho}(C_2) = q,\quad
\chi_{\rho}(C_3) = r,\quad
\chi_{\rho}(C_4) = s.
$$
Then $p,q,r,s$ are pairwise distinct. Because the first two columns of the character table are integral, we have $p,q\in \mathbb{Z}$. Likewise $r,s\in \mathbb{Z}[\omega]$, and since the coefficients of $\rho$ in the basis $\{1,\psi,\lambda,\overline{\lambda}\}$ are integers, $r$ and $s$ are conjugate over $\mathbb{Q}$.

Since $\psi \in \mathbb{Z}[\rho]$, there exists a polynomial $f\in \mathbb{Z}[x]$ of degree at most 3 such that
$$
f(p) = 3,\qquad f(q) = -1,\qquad f(r) = f(s) = 0.
$$
Set
$$
h(x) = (x-r)(x-s).
$$
Now $r+s$ and $rs$ are rational algebraic integers, hence ordinary integers, so $h(x)$ is monic in $\mathbb{Z}[x]$. Because $h$ is monic and divides $f$ in $\mathbb{C}[x]$, it also divides $f$ in $\mathbb{Z}[x]$. Write
$$
f(x) = h(x)u(x),\qquad
u(x)\in \mathbb{Z}[x],\qquad
\deg u \leq 1.
$$
Next, the multiplicity of $\psi$ in $\rho$ is
$$
\langle \rho,\psi\rangle
=
\frac{1}{12}\big(p\overline{\psi}(C_1)+3q\overline{\psi}(C_2)\big)
=
\frac{1}{12}(3p-3q)
=
\frac{p-q}{4}.
$$
Hence $4 \mid (p-q)$.

If $u$ is constant, say $u(x)=\ell$, then
$$
\ell h(p) = 3,\qquad \ell h(q) = -1.
$$
Therefore $\ell = \pm 1$, and so
$$
h(p) - h(q) = \pm 4.
$$
Since $h\in \mathbb{Z}[x]$, the integer $p-q$ divides $h(p)-h(q)$. Together with $4\mid (p-q)$, this forces $|p-q|=4$.

If $u$ is linear, then $u(p)$ and $u(q)$ are integers dividing 3 and 1 respectively, so
$$
u(p),u(q)\in \{\pm 1,\pm 3\}.
$$
Consequently
$$
|u(p)-u(q)| \in \{0,2,4\}.
$$
Since $u\in \mathbb{Z}[x]$ is linear, $p-q$ divides $u(p)-u(q)$. Because $p\neq q$ and $4\mid (p-q)$, we again obtain
$$
|p-q| = 4.
$$

Replacing $\rho$ by $-\rho$ if necessary, we may assume that
$$
p - q = 4.
$$
Since adding an integer multiple of the trivial character does not change the subring it generates, we may also replace $\rho$ by $\rho - q$ and therefore assume
$$
q = 0,\qquad p = 4.
$$

Now consider the character $\lambda$. Because $\lambda \in \mathbb{Z}[\rho]$, there exists $g \in \mathbb{Z}[x]$ of degree at most 3 such that
$$
g(p) = g(q) = 1,\qquad
g(r) = \omega,\qquad
g(s) = \omega^2.
$$
Hence $g(x)-1$ vanishes at $p$ and $q$, so
$$
g(x) = (x-p)(x-q)(kx+b) + 1,\qquad k,b\in \mathbb{Z},
$$
where $kx+b \neq 0$ at $x=r$ because $g(r)=\omega\neq 1$. Evaluating at $r$ gives
$$
|(r-p)(r-q)(kr+b)| = |\omega - 1| = \sqrt{3}.
$$
Write
$$
r = \frac{m}{2} + \frac{\sqrt{3}}{2}ni
\qquad (m,n\in \mathbb{Z}).
$$
Since $r\neq s$, we have $n\neq 0$. Moreover
$kr+b \in \mathbb{Z}[\omega]\setminus\{0\}$, so
$$
|kr+b| \geq 1.
$$
It remains to estimate $|(r-p)(r-q)|$. Using $p=4$ and $q=0$, we obtain
$$
|(r-p)(r-q)|^2
=
\left(\frac{3n^2}{4}+\left(\frac{m}{2}-4\right)^2\right)
\left(\frac{3n^2}{4}+\left(\frac{m}{2}\right)^2\right).
$$
This expression is increasing in $n^2$, so it is bounded below by the case $n^2=1$. If we put
$$
u = \frac{m}{2} - 2,
$$
then
$$
|(r-p)(r-q)|^2
\geq
\left(u^2 -4u + \frac{19}{4}\right)
\left(u^2 +4u + \frac{19}{4}\right)
=
12 + \frac{(4u^2 - 13)^2}{16}
\geq 12.
$$
Therefore
$$
|(r-p)(r-q)| \geq 2\sqrt{3}.
$$
Combining the two inequalities yields
$$
|(r-p)(r-q)(kr+b)| \geq 2\sqrt{3} > \sqrt{3},
$$
contradicting the earlier identity. Therefore
$R_{\mathbb{C}}(A_4)$ is not monogenic, i.e. $\mu(A_4)>1$.
\end{proof}

\subsection{$A_5$}
The alternating group $A_5$, of order $60$, is the smallest non-abelian simple group; in contrast to $A_4$, its character ring is monogenic. Put
$$
\alpha=\frac{1+\sqrt5}{2},\qquad \beta=\frac{1-\sqrt5}{2}.
$$
The conjugacy classes of $A_5$ have sizes $1,15,20,12,12$, and the character table is
$$
\begin{array}{c|ccccc}
 & 1A & 2A & 3A & 5A & 5B \\ \hline
\chi_1 & 1 & 1 & 1 & 1 & 1 \\
\chi_2 & 3 & -1 & 0 & \alpha & \beta \\
\chi_3 & 3 & -1 & 0 & \beta & \alpha \\
\chi_4 & 4 & 0 & 1 & -1 & -1 \\
\chi_5 & 5 & 1 & -1 & 0 & 0
\end{array}
$$
where $1A,2A,3A$ denote the classes of the identity, double transpositions, and $3$-cycles, and $5A,5B$ the two classes of $5$-cycles.

\begin{proposition}\label{prop:a5-monogenic}
We have $\mu(A_5)=1$; in fact $R_{\mathbb{C}}(A_5)=\mathbb{Z}[\chi_2]$.
\end{proposition}
\begin{proof}
By the orthogonality relations (Proposition~\ref{prop:orthogonality}),
$$
|\det T_{A_5}|^2=\prod_{j=1}^5 \frac{|A_5|}{|C_j|}=60\cdot 4\cdot 3\cdot 5\cdot 5=18000,
$$
so $|\det T_{A_5}|=60\sqrt5$.

Take $\rho=\chi_2$, whose values on the five classes are $(a_1,\ldots,a_5)=(3,-1,0,\alpha,\beta)$. The three differences among $3,-1,0$ contribute $(-4)(-3)(1)=12$. For the remaining factors, using $\alpha+\beta=1$ and $\alpha\beta=-1$, we have
$$
(\alpha-3)(\alpha+1)\alpha=-3\alpha-1,\qquad
(\beta-3)(\beta+1)\beta=-3\beta-1,
$$
and $(-3\alpha-1)(-3\beta-1)=9\alpha\beta+3(\alpha+\beta)+1=-5$. Since $\beta-\alpha=-\sqrt5$, altogether
$$
\Van(\chi_2)=12\cdot(-5)\cdot(-\sqrt5)=60\sqrt5.
$$
Thus $|\Van(\chi_2)|=60\sqrt5=|\det T_{A_5}|$, so $\mu(A_5)=1$, and Theorem~\ref{thm:power-basis} gives $R_{\mathbb{C}}(A_5)=\mathbb{Z}[\chi_2]$.
\end{proof}

\textbf{Remark.} Since $A_4$ embeds in $A_5$, the pair $(A_4,A_5)$ shows that monogenicity is not inherited by subgroups: $\mu(A_5)=1$ while its subgroup $A_4$ satisfies $\mu(A_4)>1$ (Theorem~\ref{thm:a4-not-monogenic}).

\subsection{$\SL(2,\mathbb{F}_q)$}
We conclude with a family coming from finite groups of Lie type.

The complete character table of $\SL(2,\mathbb{F}_q)$ is classical; see \cite{1,3}. For the present paper, the following summary of the irreducible families is enough.

\begin{proposition}[Irreducible families for $\SL(2,\mathbb{F}_q)$]\label{prop:sl2-irreducibles}
Let $q$ be a prime power. Then $R_{\mathbb{C}}(\SL(2,\mathbb{F}_q))$ is the free abelian group on the irreducible characters, and these irreducibles fall into the following families.

\begin{enumerate}
\item If $q$ is even, there are:
\begin{enumerate}
\item[(a)] the trivial character $1$;
\item[(b)] the Steinberg character $\operatorname{St}$ of degree $q$;
\item[(c)] $(q-2)/2$ principal-series characters of degree $q+1$, parametrized by nontrivial characters of $\mathbb{F}_q^\times$ up to inversion;
\item[(d)] $q/2$ cuspidal characters of degree $q-1$, parametrized by characters of the norm-one torus in $\mathbb{F}_{q^2}^\times$.
\end{enumerate}
In particular, the number of irreducible characters is $q+1$.

\item If $q$ is odd, there are:
\begin{enumerate}
\item[(a)] the trivial character $1$;
\item[(b)] the Steinberg character $\operatorname{St}$ of degree $q$;
\item[(c)] $(q-3)/2$ principal-series characters of degree $q+1$;
\item[(d)] $(q-1)/2$ discrete-series characters of degree $q-1$;
\item[(e)] two exceptional constituents of degree $(q+1)/2$;
\item[(f)] two exceptional constituents of degree $(q-1)/2$.
\end{enumerate}
In particular, the number of irreducible characters is $q+4$.
\end{enumerate}
The exceptional characters arise from the quadratic boundary cases for the split and nonsplit maximal tori.
\end{proposition}
\begin{proof}
This is a standard reading of the ordinary character tables of $\SL(2,\mathbb{F}_q)$. For $q$ even, the irreducible characters are exactly the trivial, Steinberg, principal-series, and cuspidal families. For $q$ odd, the same two large families occur, but the quadratic characters of the split and nonsplit tori yield reducible boundary cases, producing the four exceptional constituents listed above. The formulas for the numbers and dimensions are the standard ones in the literature; see \cite[Chapter 8]{1} or \cite{3}.
\end{proof}

\begin{corollary}\label{cor:sl2-rank}
The rank of $R_{\mathbb{C}}(\SL(2,\mathbb{F}_q))$ as a free abelian group is
$$
q+1 \quad (q \text{ even}),\qquad
q+4 \quad (q \text{ odd}).
$$
Consequently, the determinant of its character table satisfies the usual orthogonality formula.
\end{corollary}

The full multiplication table in this basis is considerably more involved than in the dihedral case, so we only record the structural consequence relevant to the present paper.

\textbf{Remark.} For every field $\mathbb{F}\supseteq \mathbb{Q}$, the algebra
$$
R_{\mathbb{C}}(\SL(2,\mathbb{F}_q))
\otimes_{\mathbb{Z}}\mathbb{F}
$$
is monogenic by Theorem~\ref{thm:superfaithful-existence}. For the integral ring $R_{\mathbb{C}}(\SL(2,\mathbb{F}_q))$ we have not found a reliable one-generator presentation in the literature, and we therefore do not claim integral monogenicity here. What the standard tables do provide is the precise additive structure recorded in Proposition~\ref{prop:sl2-irreducibles}; determining whether that order is monogenic over $\mathbb{Z}$ appears to require additional arithmetic input beyond the classification of irreducibles. The smallest case is $\SL(2,\mathbb{F}_2)\cong S_3$, whose representation ring is monogenic because it is the odd dihedral case $D_3$.

\section{Conclusion}
The character ring of a finite group behaves very differently over $\mathbb{F}\supseteq\mathbb{Q}$ and over $\mathbb{Z}$. After tensoring with a characteristic-zero field, every finite group has a superfaithful representation, hence a monogenic character algebra. Over $\mathbb{Z}$, the index $[\,R_{\mathbb{C}}(G):\mathbb{Z}[\rho]\,]$ and the invariant $\mu(G)$ measure how far $R_{\mathbb{C}}(G)$ is from being generated by a single element. The examples above show both positive and negative phenomena: $\mu(G)=1$ for cyclic abelian groups, odd dihedral groups, the symmetric groups $S_n$ with $n<4$, and $A_5$ (so these rings are monogenic), whereas $\mu(G)>1$ for non-cyclic abelian groups, even dihedral groups, all $S_n$ with $n\ge 4$, and $A_4$ (so these rings are not monogenic). The family $\SL(2,\mathbb{F}_q)$ illustrates that even when the irreducible characters are explicitly known, the integral ring structure can remain subtle.

What is still missing is a general structure theorem. We do not have a classification of the rings $R_{\mathbb{C}}(G)$ comparable to the characteristic-zero case, where Theorem~\ref{thm:superfaithful-existence} gives a complete answer via a single superfaithful representation. In general, describing $R_{\mathbb{C}}(G)$ --- or even deciding whether it is monogenic --- appears to be a difficult problem, and the tools developed here (the Vandermonde criterion, the Smith normal form, and the invariant $\mu(G)$) are only a first step. There is no known way to read off the monogenicity, or the full multiplication table, of $R_{\mathbb{C}}(G)$ from any coarse invariant of $G$; each family treated above required an argument specific to its character values.

The difficulty already shows at the level of subgroups, where no simple hereditary principle holds. Neither monogenicity nor non-monogenicity is inherited by subgroups. Indeed, $A_4\le A_5$ while $\mu(A_5)=1$ and $\mu(A_4)>1$, so monogenicity fails to descend; conversely, the non-monogenic group $A_4$ contains the cyclic subgroup $C_3$, for which $\mu(C_3)=1$, so non-monogenicity fails to descend as well. Thus the passage from $G$ to a subgroup does not control the monogenicity of the character ring in either direction, which is further evidence that a general structure theory for the rings $R_{\mathbb{C}}(G)$ will require genuinely new input.

\section*{Acknowledgements}
This project originated from the 2025 Yau Mathcamp, held at the Shanghai Institute for Mathematics and Interdisciplinary Sciences (SIMIS). We thank SIMIS for its support and Professor Bong Lian for organizing the camp. We are especially grateful to Professor Chenglong Yu for teaching the course on representation theory and for his guidance, which provided the essential theoretical background for this work. We also thank our teammate Naïm Fouquet for the stimulating discussions at the beginning of this project. Finally, we thank the course teaching assistants, Zijun Li and Yifan Jia, for their help and encouragement.

\end{document}